\documentclass[12pt,reqno,twoside]{amsart}

\usepackage[T1]{fontenc}
\usepackage[utf8]{inputenc}
\usepackage{lmodern}
\usepackage{microtype}
\usepackage[a4paper,inner=0.9in,outer=0.9in,top=1.2in,bottom=1.4in]{geometry}

\usepackage{amsmath,amssymb,amsthm,mathtools}
\usepackage{bm}
\usepackage{mathrsfs}
\usepackage{dsfont}
\usepackage{cite}

\usepackage{graphicx,tikz,caption,subcaption}
\usepackage{enumitem}

\usepackage[colorlinks=true,linkcolor=blue!50!black,citecolor=green!40!black,urlcolor=magenta!60!black]{hyperref}
\usepackage[nameinlink,capitalize]{cleveref}

\numberwithin{equation}{section}

\theoremstyle{plain}
\newtheorem{theorem}{Theorem}[section]

\theoremstyle{definition}
\newtheorem{lemma}[theorem]{Lemma}

\theoremstyle{remark}
\newtheorem{remark}[theorem]{Remark}

\title[The Diffusive Hamilton--Jacobi Equation in a Half-Space]
{Nonstationary Entire Solutions of the Diffusive Hamilton--Jacobi Equation in a Half-Space}

\author[M. Jleli]{Mohamed Jleli}
\address{(M. Jleli) Department of Mathematics, College of Science, King Saud University, Riyadh 11451, Saudi Arabia}
\email{jleli@ksu.edu.sa}

\author[B. Samet]{Bessem Samet}
\address{(B. Samet) Department of Mathematics, College of Science, King Saud University, Riyadh 11451, Saudi Arabia}
\email{bsamet@ksu.edu.sa}

\date{}

\begin{document}

\begin{abstract}
We establish the existence of positive nonstationary entire solutions to the diffusive Hamilton--Jacobi
equation $u_t-\Delta u=|\nabla u|^p$ in a half-space with homogeneous Dirichlet boundary conditions for
every $1<p<2$, thereby settling a conjecture of Chabi and Souplet. More precisely, we construct a solution
of the form $u(x,t)=U(x_N,t)$ such that $U(x_N,t)\to 0$ as $t\to-\infty$, locally uniformly with respect to
$x_N\in[0,\infty)$, and $U(x_N,t)/x_N\to 1$ as $x_N\to+\infty$, locally uniformly with respect to
$t\in\mathbb{R}$. Our construction also establishes the sharpness of the sublinear growth condition in a
Liouville-type theorem of Chabi and Souplet for ancient solutions in the subquadratic regime, by showing
that this condition cannot be relaxed to linear growth. The proof combines sub- and supersolutions derived
from a traveling-wave profile, stationary boundary barriers, and a parabolic compactness argument.
\end{abstract}



\maketitle

\section{Introduction and main result}

Let $N\geq 1$ be an integer and let $p>1$. We denote by
\[
\mathbb{R}^N_+:=\{x=(x_1,\ldots,x_N)\in\mathbb{R}^N:
x_N>0\}
\]
the upper half-space in $\mathbb{R}^N$. We are concerned with entire solutions of the diffusive
Hamilton--Jacobi equation with homogeneous Dirichlet boundary conditions:
\begin{equation}\label{eq:problem}
\begin{cases}
u_t-\Delta u=|\nabla u|^p
& \text{in } \mathbb{R}^N_+\times\mathbb{R},\\
u=0
& \text{on } \partial\mathbb{R}^N_+\times\mathbb{R}.
\end{cases}
\end{equation}
By an entire solution of \eqref{eq:problem}, we mean a function
\[
u\in C^{2,1}(\mathbb{R}^N_+\times\mathbb{R})\cap C(\overline{\mathbb{R}^N_+}\times\mathbb{R})
\]
satisfying the equation pointwise in $\mathbb{R}^N_+\times\mathbb{R}$ and the prescribed boundary condition.
An entire solution is said to be nonstationary if $u_t\not\equiv 0$.

The diffusive Hamilton--Jacobi equation arises naturally in stochastic optimal control, where nonlinearities
involving the gradient of the value function appear in the associated Hamilton--Jacobi--Bellman equations
(see \cite{DaLioLey,FlemingSoner,Lions}). It also plays an important role in the mathematical modeling of
surface growth, particularly in deposition processes, where the evolution of an interface is governed
by both diffusion and slope-dependent growth mechanisms 
(see \cite{Gilding2005,GildingGueddaKersner,HalpinHealyZhang}). In the quadratic case $p=2$, it is obtained
from the Kardar--Parisi--Zhang (KPZ) equation \cite{KPZ} by removing the stochastic forcing and normalizing
the coefficients, while other values of $p$ lead to generalized deterministic KPZ equations 
(see \cite{Gilding2005,GildingGueddaKersner}).

From a mathematical viewpoint, the diffusive Hamilton--Jacobi equation is a prototype of nonlinear parabolic
equations with first-order nonlinearities. Its mathematical theory has been extensively developed over the
past few decades. In particular, existence, uniqueness and regularity of solutions, as well as local 
well-posedness in Lebesgue spaces, have been investigated in
\cite{BarlesDaLio,BenArtziSoupletWeissler,GildingGueddaKersner}. Global existence, decay estimates and
large-time behavior have been studied in \cite{BarlesPorrettaTchamba,BenArtzi,Gilding2005}.
Other notable qualitative phenomena include extinction and non-extinction for equations with gradient
absorption \cite{BenachourLaurencotSchmittSouplet}, and boundary gradient blow-up in the superquadratic case
$p>2$ \cite{FilippucciPucciSouplet}.

The classification of entire and ancient solutions is a central issue in the qualitative theory of nonlinear
parabolic equations. Beyond their intrinsic interest, Liouville-type theorems, combined with suitable
rescaling arguments, provide powerful tools for deriving a priori estimates and describing singularity
formation and asymptotic behavior (see, e.g., \cite{FilippucciPucciSouplet,PolacikQuittnerSouplet}).

For the diffusive Hamilton--Jacobi equation in a half-space, a natural question is whether nonstationary
entire solutions exist. In this context, Chabi and Souplet \cite{ChabiSouplet2025} recently investigated
entire and ancient solutions of the diffusive Hamilton--Jacobi equation, both in the whole space and in a
half-space.

For problem \eqref{eq:problem} with $p>2$, Chabi and Souplet established a strong rigidity result. More
precisely, they proved that every entire solution is stationary and depends only on the normal variable
$x_N$, without imposing any growth restriction at infinity (see \cite[Theorem 3]{ChabiSouplet2025}).
The situation is substantially different in the quadratic case $p=2$, for which positive nonstationary
entire solutions of \eqref{eq:problem} exist. An explicit example is given by
\[
u(x,t)=\log\left(1+e^t\sinh(x_N)\right), \qquad (x,t)\in\mathbb{R}^N_+\times\mathbb{R},
\]
see \cite[formula (2.10)]{ChabiSouplet2025}. In view of this contrast between the quadratic and
superquadratic cases, the authors conjectured that \eqref{eq:problem} also admits nonstationary entire
solutions in the subquadratic case $1<p<2$ (see \cite[Remark 2.3(iii)]{ChabiSouplet2025}).

The main purpose of the present paper is to give an affirmative answer to this conjecture. More precisely,
we establish the existence of a positive nonstationary entire solution and describe its spatial and temporal
asymptotic behavior.

Our main result reads as follows.

\begin{theorem}\label{T1.1}
Let $N\geq 1$ and $1<p<2$. Then problem \eqref{eq:problem} admits a positive nonstationary
entire solution $u$ of the form
\[
u(x,t)=U(x_N,t),\qquad
(x,t)\in\mathbb{R}^N_+\times\mathbb{R},
\]
where $U:[0,\infty)\times\mathbb{R}\to\mathbb{R}$ satisfies
\begin{equation}\label{eq:time-asymptotic}
\lim_{t\to-\infty}U(s,t)=0,
\end{equation}
locally uniformly with respect to $s\in[0,\infty)$, and
\begin{equation}\label{eq:space-asymptotic}
\lim_{s\to+\infty}\frac{U(s,t)}{s}=1,
\end{equation}
locally uniformly with respect to $t\in\mathbb{R}$.
\end{theorem}

\begin{remark}
(i) Combining Theorem \ref{T1.1} with \cite[Theorem 3 and formula (2.10)]{ChabiSouplet2025},
we obtain a complete characterization of the range of exponents $p>1$ for which \eqref{eq:problem} admits
nonstationary entire solutions. More precisely, such solutions exist if and only if $1<p\leq 2$.

\medskip
\noindent (ii) Our construction also establishes the optimality of the sublinear growth condition in
\cite[Theorem 5]{ChabiSouplet2025} in the subquadratic case $1<p<2$, thereby answering the question raised
in \cite[Remark 2.3(i)]{ChabiSouplet2025} in this range. Indeed, let $u$ be the positive entire solution
constructed in the proof of Theorem \ref{T1.1} and set
\[
\Gamma_R=\{x\in\mathbb{R}^N:0<x_N<R\}, \qquad R>0.
\]
By \eqref{eq:limit-barriers} and the monotonicity of $F$ (see \eqref{eq:F-properties}), where $F$ is defined
by \eqref{eq:F}, we have, for every $\varepsilon>0$,
\[
F(R-\varepsilon)-F(-\varepsilon)\leq\sup_{(x,t)\in\Gamma_R\times(-\infty,-\varepsilon]} |u(x,t)|
\leq F(R-\varepsilon).
\]
Here, the lower bound is obtained by taking $t=-\varepsilon$ and letting $x_N\to R^-$. It follows from
\eqref{eq:F-asymptotic} that
\[
\lim_{R\to+\infty}\frac{1}{R}\sup_{(x,t)\in\Gamma_R\times(-\infty,-\varepsilon]}|u(x,t)|=1.
\]
Moreover, the restriction of $u$ to $\mathbb{R}^N_+\times(-\infty,0)$ is nonstationary by its positivity and
\eqref{eq:time-asymptotic}. Consequently, the sublinear growth condition in 
\cite[Theorem 5, condition (2.7)]{ChabiSouplet2025} is optimal in the subquadratic case, in the sense
that $o(R)$ cannot be replaced by $O(R)$.
\end{remark}

Our approach is based on the method of sub- and supersolutions combined with a parabolic compactness
argument. The key idea is to construct a pair of ordered sub- and supersolutions from a suitable 
traveling-wave profile. Using the global existence and comparison results recently established by
Chabi \cite{Chabi2026}, we construct a sequence of approximate solutions defined for $t>-n$, with 
$n\to+\infty$. Interior gradient estimates and standard parabolic regularity theory then allow us to extract
a solution defined for all $t\in\mathbb{R}$. A crucial step is to ensure that the homogeneous Dirichlet
boundary condition is preserved in the limiting process. To this end, we exploit a family of
stationary solutions as boundary barriers, using the fact that, in the subquadratic regime $1<p<2$, these
solutions can attain arbitrarily large values at a fixed positive distance from the boundary while vanishing
on the boundary. Finally, the bounds inherited from the traveling-wave construction yield the positivity,
nonstationarity and asymptotic behavior of the limiting solution.

The remainder of the paper is organized as follows. Section \ref{sec2} collects the auxiliary results needed
in the proof, including the construction of traveling-wave and stationary barriers. Section \ref{sec3} is
devoted to the proof of Theorem \ref{T1.1}.

\section{Preliminaries}\label{sec2}

Throughout this section, we assume that $1<p<2$ and set
\[
\beta=\frac{1}{p-1}>1.
\]
We first collect some auxiliary results from \cite{Chabi2026,ChabiSouplet2025} concerning global existence,
comparison principles, and interior gradient estimates for the one-dimensional diffusive Hamilton--Jacobi
equation.

\begin{lemma}\label{L2.1}
The following assertions hold.

\begin{enumerate}
\item[(i)] Let $f\in C([0,\infty))$ satisfy $f(0)=0$ and
\[
0\leq f(x)\leq A(1+x),\qquad x\geq 0,
\]
for some $A>0$. Then the problem
\begin{equation}\label{eq:cauchy}
\begin{cases}
u_t-u_{xx}=|u_x|^p,& x>0,\ t>0,\\
u(0,t)=0,& t>0,\\
u(x,0)=f(x),& x\geq 0,
\end{cases}
\end{equation}
admits a nonnegative global classical solution
\[
u\in C^{2,1}((0,\infty)\times(0,\infty))
\cap C([0,\infty)\times[0,\infty)).
\]

\item[(ii)] Let $u$ be the solution obtained in (i)
and let $T>0$. Suppose that $\underline{u}$ and
$\overline{u}$ are nonnegative functions in
\[
C^{2,1}((0,\infty)\times(0,T))
\cap C([0,\infty)\times[0,T])
\]
satisfying
\[
\underline{u}_t-\underline{u}_{xx}
\leq |\underline{u}_x|^p,
\qquad
\overline{u}_t-\overline{u}_{xx}
\geq |\overline{u}_x|^p
\]
in $(0,\infty)\times(0,T)$.
Assume that
\[
\underline{u}(0,t)=0,\qquad 0\leq t\leq T,
\]
\[
\sup_{(x,t)\in(0,\infty)\times(0,T)}
|\underline{u}_x(x,t)|<\infty,
\]
and
\[
\underline{u}(x,0)\leq f(x)\leq
\overline{u}(x,0),\qquad x\geq 0.
\]
Then
\begin{equation}\label{eq:comparison}
\underline{u}(x,t)\leq u(x,t)\leq
\overline{u}(x,t),
\qquad x\geq 0,\quad 0\leq t\leq T.
\end{equation}

\item[(iii)] Let $r,T>0$, $x_0\in\mathbb{R}$, and set
\[
Q_{r,T}(x_0):=(x_0-r,x_0+r)\times(0,T).
\]
Let $v\in C^{2,1}(Q_{r,T}(x_0))$ be a nonnegative
solution of
\[
v_t-v_{xx}=|v_x|^p
\quad\text{in }Q_{r,T}(x_0)
\]
such that 
\[
M=\sup_{Q_{r,T}(x_0)}v<\infty.
\]
Then there exists a constant $C_p>0$, depending
only on $p$, such that
\begin{equation}\label{eq:gradient-estimate}
|v_x(x,t)|
\leq C_p\left[
\frac{M}{r}
+\left(\frac{M}{\min\{r^2,t\}}\right)^{1/p}
\right]
\end{equation}
for all $(x,t)\in Q_{r/2,T}(x_0)$.
\end{enumerate}
\end{lemma}

\begin{proof}
(i) By the assumptions on $f$, we have
\[
\lim_{\delta\to0^+}\sup_{0<x<\delta}f(x)=0
\quad\text{and}\quad \sup_{x>0}\frac{f(x)}{(1+x)^{\beta+1}}\leq A.
\]
Thus $f$ belongs to the admissible class $X$ introduced in \cite[Section 2.1]{Chabi2026}.
Since $1<\beta+1$, assertion (i) follows from \cite[Theorems 2.2 and 2.4(i)]{Chabi2026}
by taking $\gamma=1$ in the latter theorem.

\medskip 
\noindent (ii) By \cite[Theorem 2.2]{Chabi2026}, the solution $u$ obtained in (i) belongs to the class $Y_T$
defined in \cite[(2.2)]{Chabi2026} for every $T>0$. Hence, by \cite[Proposition 3.1]{Chabi2026}, we have
\[
u(x,t)\leq\overline{u}(x,t), \qquad x>0,\quad 0<t<T.
\]
On the other hand, the boundedness of $\underline{u}_x$ and the condition $\underline{u}(0,t)=0$ imply that
\[
\lim_{\delta\to0^+}\sup_{\substack{0<x<\delta\\0<t<T}}\underline{u}(x,t)=0.
\]
Moreover, by the boundedness of $\underline{u}_x$ and the fact that $\beta>1$, there exists a constant $C>0$
such that
\[
|\underline{u}_x(x,t)|\leq C(1+x)^\beta, \qquad x>0,\quad 0<t<T.
\]
Therefore, by \cite[Remark 3.1(i)]{Chabi2026}, we obtain
\[
\underline{u}(x,t)\leq u(x,t), \qquad x>0,\quad 0<t<T.
\]
By continuity, both inequalities extend to $[0,\infty)\times[0,T]$, which proves \eqref{eq:comparison}.

\medskip 
\noindent (iii) The desired estimate follows from the Bernstein-type gradient estimate established in
\cite[Theorem 8]{ChabiSouplet2025} (see also \cite[Theorem A.2]{Chabi2026}), by spatial translation and 
observing that $0\leq M-v\leq M$ in $Q_{r,T}(x_0)$.
\end{proof}

We next construct a pair of ordered sub- and supersolutions by means of a traveling-wave profile.
\begin{lemma}\label{L2.2}
Let $F:\mathbb{R}\to\mathbb{R}$ be defined by
\begin{equation}\label{eq:F}
F(z)=\int_{-\infty}^z\left(1+e^{-(p-1)s}\right)^{-\beta}\,ds,\qquad z\in\mathbb{R}.
\end{equation}
Then $F\in C^\infty(\mathbb{R})$ and
\begin{equation}\label{eq:F-ode}
F'-F''=(F')^p
\quad\text{in }\mathbb{R}.
\end{equation}
Moreover,
\begin{equation}\label{eq:F-properties}
0<F(z)\leq e^z,\qquad
0<F'(z)<1,\qquad z\in\mathbb{R},
\end{equation}
and
\begin{equation}\label{eq:F-asymptotic}
\lim_{z\to+\infty}\frac{F(z)}{z}=1.
\end{equation}

Define
\begin{equation}\label{eq:barriers}
\underline{u}(x,t)=F(x+t)-F(t),
\qquad
\overline{u}(x,t)=F(x+t),
\end{equation}
for $(x,t)\in[0,\infty)\times\mathbb{R}$. Then
\begin{equation}\label{eq:sub-super}
\underline{u}_t-\underline{u}_{xx}\leq |\underline{u}_x|^p,\qquad
\overline{u}_t-\overline{u}_{xx}=|\overline{u}_x|^p
\end{equation}
in $(0,\infty)\times\mathbb{R}$. Furthermore,
\begin{equation}\label{eq:barriers-boundary}
\underline{u}(0,t)=0<\overline{u}(0,t), \qquad t\in\mathbb{R},
\end{equation}
and
\begin{equation}\label{eq:barriers-order}
0<\underline{u}(x,t)<\overline{u}(x,t), \qquad \underline{u}(x,t)\leq x,
\end{equation}
for all $(x,t)\in(0,\infty)\times\mathbb{R}$.
\end{lemma}

\begin{proof}
It is readily seen that $F$ is well defined, belongs to $C^\infty(\mathbb{R})$, and satisfies
\eqref{eq:F-ode}, \eqref{eq:F-properties} and \eqref{eq:F-asymptotic}.
We now turn to the functions $\underline{u}$ and $\overline{u}$ defined in \eqref{eq:barriers}.
By \eqref{eq:F-ode} and \eqref{eq:F-properties}, we have
\[
\begin{aligned}
\overline{u}_t-\overline{u}_{xx}
&=F'(x+t)-F''(x+t)\\
&=|F'(x+t)|^p\\
&=|\overline{u}_x|^p
\end{aligned}
\]
in $(0,\infty)\times\mathbb{R}$. Similarly, using the positivity of $F'$, we obtain
\[
\begin{aligned}
\underline{u}_t-\underline{u}_{xx}
&=F'(x+t)-F''(x+t)-F'(t)\\
&=|\underline{u}_x|^p-F'(t)\\
&\leq|\underline{u}_x|^p
\end{aligned}
\]
in $(0,\infty)\times\mathbb{R}$. Thus \eqref{eq:sub-super} holds. Moreover, \eqref{eq:barriers-boundary}
follows directly from \eqref{eq:barriers} and the positivity of $F$.

Finally, since $F$ is positive and strictly increasing,
\[
0<F(x+t)-F(t)<F(x+t), \qquad x>0,\quad t\in\mathbb{R}.
\]
Furthermore, since $F'<1$, we have
\[
\underline{u}(x,t)=\int_t^{x+t}F'(s)\,ds\leq x, \qquad x>0,\quad t\in\mathbb{R}.
\]
This proves \eqref{eq:barriers-order} and completes the proof.
\end{proof}

Our last auxiliary result concerns a family of stationary solutions that will be used as barriers near the
boundary $x=0$.

\begin{lemma}\label{L2.3}
For $a>0$, let
\begin{equation}\label{eq:Sa}
S_a(x)=\frac{a^{1-\beta}
-\left(a+(p-1)x\right)^{1-\beta}}{2-p},
\qquad x\geq 0.
\end{equation}
Then $S_a\in C^\infty([0,\infty))$ and
\begin{equation}\label{eq:Sa-ode}
-S_a''=|S_a'|^p \quad\text{in }(0,\infty), \qquad S_a(0)=0.
\end{equation}
Moreover,
\begin{equation}\label{eq:Sa-upper}
0\leq S_a(x)\leq a^{-\beta}x, \qquad x\geq 0,
\end{equation}
and
\begin{equation}\label{eq:Sa-limit}
\lim_{a\to0^+}S_a(x)=+\infty, \qquad x>0.
\end{equation}
In particular, for every $A>0$, there exists $a>0$ such that
\begin{equation}\label{eq:Sa-lower}
S_a(x)\geq Ax,\qquad 0\leq x\leq 1.
\end{equation}
\end{lemma}

\begin{proof}
The family defined in \eqref{eq:Sa} corresponds, up to a reparametrization, to the stationary solutions
given in \cite[formula (2.12)]{ChabiSouplet2025}. It is readily seen that $S_a\in C^\infty([0,\infty))$
and satisfies \eqref{eq:Sa-ode} and \eqref{eq:Sa-upper}. Moreover, since $\beta>1$, \eqref{eq:Sa-limit}
follows directly from \eqref{eq:Sa}.

Given $A>0$, it follows from \eqref{eq:Sa-limit} that there exists $a>0$ such that $S_a(1)\geq A$.
In view of \eqref{eq:Sa-ode}, $S_a$ is concave and $S_a(0)=0$. Consequently,
\[
S_a(x)\geq xS_a(1)\geq Ax, \qquad 0\leq x\leq 1.
\]
This proves \eqref{eq:Sa-lower} and completes the proof.
\end{proof}

\section{Proof of Theorem \ref{T1.1}}\label{sec3}

\begin{proof}
It suffices to construct a positive nonstationary entire solution $U$ of
\begin{equation}\label{eq:one-dimensional}
\begin{cases}
U_t-U_{xx}=|U_x|^p,& x>0,\ t\in\mathbb{R},\\
U(0,t)=0,& t\in\mathbb{R},
\end{cases}
\end{equation}
satisfying \eqref{eq:time-asymptotic} and \eqref{eq:space-asymptotic}.
Indeed, the function $u(x,t)=U(x_N,t)$ then satisfies all the
requirements of Theorem \ref{T1.1}. We proceed in four steps.

\medskip
\noindent\textbf{Step 1. Construction of approximate solutions.}
For every integer $n\geq 1$, let
\[
f_n(x)=\underline{u}(x,-n)=F(x-n)-F(-n),
\qquad x\geq 0,
\]
where $F$ and $\underline{u}$ are defined in \eqref{eq:F}
and \eqref{eq:barriers}, respectively.
By Lemma \ref{L2.2}, we have
\[
f_n\in C^\infty([0,\infty)),\qquad f_n(0)=0,
\qquad 0\leq f_n(x)\leq x,\quad x\geq 0.
\]
Hence, by Lemma \ref{L2.1}(i) and a time translation,
there exists a nonnegative global classical solution
$u_n$ of
\begin{equation}\label{eq:approximate}
\begin{cases}
(u_n)_t-(u_n)_{xx}=|(u_n)_x|^p,
& x>0,\ t>-n,\\
u_n(0,t)=0,& t>-n,\\
u_n(x,-n)=f_n(x),& x\geq 0.
\end{cases}
\end{equation}
Moreover,
\[
u_n\in C^{2,1}((0,\infty)\times(-n,\infty))
\cap C([0,\infty)\times[-n,\infty)).
\]

Let $\overline{u}$ be defined by \eqref{eq:barriers}.
In view of Lemma \ref{L2.2}, the functions
$\underline{u}$ and $\overline{u}$ are respectively
a subsolution and a supersolution of the equation
in \eqref{eq:approximate}.
Moreover, by \eqref{eq:barriers-boundary} and
\eqref{eq:barriers-order}, both functions are nonnegative
on $[0,\infty)\times\mathbb{R}$ and
$\underline{u}(0,t)=0$ for all $t\in\mathbb{R}$.
We also have
\[
\underline{u}(x,-n)=f_n(x)\leq\overline{u}(x,-n),
\qquad x\geq 0,
\]
and
\[
|\underline{u}_x(x,t)|=F'(x+t)\leq 1,
\qquad (x,t)\in(0,\infty)\times\mathbb{R}.
\]
Consequently, applying Lemma \ref{L2.1}(ii) after
a time translation on $[-n,T]$, with $T>-n$ arbitrary,
we obtain
\begin{equation}\label{eq:uniform-barriers}
F(x+t)-F(t)\leq u_n(x,t)\leq F(x+t),
\qquad x\geq 0,\quad t\geq -n.
\end{equation}

\medskip
\noindent\textbf{Step 2. Interior compactness and passage to the limit.}
Fix $0<\delta<L$ and $T>0$, and set
\[
K=[\delta,L]\times[-T,T].
\]
By \eqref{eq:uniform-barriers} and the monotonicity of $F$
(see \eqref{eq:F-properties}), for every $n>T+1$, we have
\[
0\leq u_n(x,t)\leq F(L+T+2)
\]
for all
\[
(x,t)\in(\delta/2,L+1)\times(-T-1,T+1).
\]
Set $r=\min\{\delta/2,1\}$ and $M=F(L+T+2)$.
For every $x_0\in[\delta,L]$, we have
\[
(x_0-r,x_0+r)\times(-T-1,T+1)
\subset(\delta/2,L+1)\times(-T-1,T+1).
\]
Applying Lemma \ref{L2.1}(iii) after the time translation
$\tau=t+T+1$ and using the upper bound $u_n\leq M$,
we obtain
\[
|(u_n)_x(x_0,t)|\leq C_p\left[
\frac{M}{r}
+\left(\frac{M}{\min\{r^2,t+T+1\}}\right)^{1/p}
\right]
\]
for all $n>T+1$, $x_0\in[\delta,L]$ and $t\in[-T,T]$.
Since $t+T+1\geq 1$ and $r\leq 1$, it follows that
\[
|(u_n)_x(x_0,t)|\leq C_p\left[
\frac{M}{r}+\left(\frac{M}{r^2}\right)^{1/p}
\right].
\]
Consequently,
\begin{equation}\label{eq:uniform-gradient}
\sup_{n>T+1}\|(u_n)_x\|_{L^\infty(K)}<\infty.
\end{equation}
Since $\delta$, $L$ and $T$ are arbitrary, both $u_n$
and $|(u_n)_x|^p$ are locally uniformly bounded in
$(0,\infty)\times\mathbb{R}$ for sufficiently large $n$.

Fix $q>3$ and $\alpha\in(0,1-3/q)$.
Applying the interior parabolic $L^q$ estimates
(see \cite[Theorem 7.22]{Lieberman})
to \eqref{eq:approximate}, we deduce that, for every
bounded cylinder $Q\Subset(0,\infty)\times\mathbb{R}$,
there exists a constant $C_Q>0$, independent of $n$,
such that
\[
\|u_n\|_{W_q^{2,1}(Q)}\leq C_Q
\]
for all sufficiently large $n$.
By the parabolic Sobolev embedding
(see \cite[Chapter II, Lemma 3.3]{LSU}), there exists
a constant $C_{Q,\alpha}>0$, independent of $n$, such that
\[
\|(u_n)_x\|_{C^{\alpha,\alpha/2}(\overline{Q})}
\leq C_{Q,\alpha}
\]
for all sufficiently large $n$.
Since the function $s\mapsto |s|^p$ is locally Lipschitz,
the sequence $(|(u_n)_x|^p)$ is also uniformly bounded
in $C^{\alpha,\alpha/2}(\overline{Q})$ for every
bounded cylinder $Q\Subset(0,\infty)\times\mathbb{R}$,
for sufficiently large $n$.

Given such a cylinder $Q$, we choose a larger bounded
cylinder $Q'$ such that
\[
Q\Subset Q'\Subset(0,\infty)\times\mathbb{R}.
\]
Applying the interior Schauder estimates
(see \cite[Theorem 4.9]{Lieberman})
to \eqref{eq:approximate} and using the uniform bounds
on $Q'$, we deduce that there exists a constant
$C'_{Q,\alpha}>0$, independent of $n$, such that
\begin{equation}\label{eq:uniform-schauder}
\|u_n\|_{C^{2+\alpha,1+\alpha/2}(\overline{Q})}
\leq C'_{Q,\alpha}
\end{equation}
for all sufficiently large $n$.
Since the heat operator has constant coefficients,
the Schauder estimates may first be applied to local
space-time mollifications of $u_n$, using the uniform
bounds on a slightly larger cylinder, and then passed
to the limit to justify \eqref{eq:uniform-schauder}.

It follows from \eqref{eq:uniform-schauder},
the Arzel\`a--Ascoli theorem and a diagonal extraction
argument that there exist a subsequence $(u_{n_j})$,
with $n_j\to+\infty$, and a function
\[
U\in C^{2,1}((0,\infty)\times\mathbb{R})
\]
such that
\begin{equation}\label{eq:local-convergence}
u_{n_j}\longrightarrow U
\quad\text{in }C_{\mathrm{loc}}^{2,1}
((0,\infty)\times\mathbb{R})
\end{equation}
as $j\to+\infty$.
Passing to the limit as $j\to+\infty$ in
\eqref{eq:approximate} and \eqref{eq:uniform-barriers}
with $n=n_j$, and using \eqref{eq:local-convergence},
we obtain
\begin{equation}\label{eq:limit-equation}
U_t-U_{xx}=|U_x|^p
\quad\text{in }(0,\infty)\times\mathbb{R}
\end{equation}
and
\begin{equation}\label{eq:limit-barriers}
F(x+t)-F(t)\leq U(x,t)\leq F(x+t),
\qquad x>0,\quad t\in\mathbb{R}.
\end{equation}

\medskip
\noindent\textbf{Step 3. Verification of the boundary condition.}
Fix $T>0$ and set
\[
A_T=\max\{1,F(1+T)\}.
\]
By Lemma \ref{L2.3}, there exists $a_T>0$,
independent of $n$, such that
\begin{equation}\label{eq:stationary-barrier}
S_{a_T}(x)\geq A_Tx,\qquad 0\leq x\leq 1,
\end{equation}
where $S_{a_T}$ is defined by \eqref{eq:Sa} with $a=a_T$.

We claim that
\begin{equation}\label{eq:boundary-comparison}
u_n(x,t)\leq S_{a_T}(x),
\qquad 0\leq x\leq 1,\quad -n\leq t\leq T.
\end{equation}
Indeed, by \eqref{eq:Sa-ode} and \eqref{eq:approximate},
\[
u_n(0,t)=S_{a_T}(0)=0,
\qquad -n\leq t\leq T.
\]
Moreover, by \eqref{eq:uniform-barriers},
\eqref{eq:stationary-barrier} and the monotonicity
of $F$ (see \eqref{eq:F-properties}), we have
\[
u_n(1,t)\leq F(1+t)\leq F(1+T)\leq S_{a_T}(1),
\qquad -n\leq t\leq T.
\]
At the initial time, since $A_T\geq 1$, we have
\[
u_n(x,-n)=f_n(x)\leq x\leq A_Tx\leq S_{a_T}(x),
\qquad 0\leq x\leq 1.
\]
Since $S_{a_T}$ is a stationary solution of
\eqref{eq:one-dimensional} by Lemma \ref{L2.3}
(see \eqref{eq:Sa-ode}), the comparison principle
on the bounded cylinder $(0,1)\times(-n,T)$
yields \eqref{eq:boundary-comparison}.

Combining \eqref{eq:Sa-upper} with
\eqref{eq:boundary-comparison}, we deduce that
\[
0\leq u_n(x,t)\leq a_T^{-\beta}x,
\qquad 0\leq x\leq 1,\quad -n\leq t\leq T.
\]
Letting $j\to+\infty$ with $n=n_j$ and using
\eqref{eq:local-convergence}, we obtain
\[
0\leq U(x,t)\leq a_T^{-\beta}x,
\qquad 0<x\leq 1,\quad t\leq T.
\]
In particular,
\[
\lim_{x\to0^+}\sup_{|t|\leq T}U(x,t)=0.
\]
Since $T>0$ is arbitrary, $U$ extends continuously to $[0,\infty)\times\mathbb{R}$ by setting
\[
U(0,t)=0,\qquad t\in\mathbb{R}.
\]
Together with \eqref{eq:limit-equation}, this shows that $U$ is an entire solution of 
\eqref{eq:one-dimensional}.

\medskip
\noindent\textbf{Step 4. Positivity, nonstationarity and asymptotic behavior.}
Since $F$ is strictly increasing (see \eqref{eq:F-properties}), it follows from \eqref{eq:limit-barriers}
that
\[
U(x,t)>0,\qquad x>0,\quad t\in\mathbb{R}.
\]
On the other hand, by \eqref{eq:F-properties} and \eqref{eq:limit-barriers}, for every $L>0$, we have
\[
0\leq\sup_{0\leq x\leq L}U(x,t)\leq F(L+t)\leq e^{L+t}, \qquad t\in\mathbb{R}.
\]
Consequently,
\[
\lim_{t\to-\infty}\sup_{0\leq x\leq L}U(x,t)=0.
\]
Since $L>0$ is arbitrary, this proves
\eqref{eq:time-asymptotic}.
The positivity of $U$, together with
\eqref{eq:time-asymptotic}, ensures that $U$
is nonstationary.

Finally, fixing $T>0$, we deduce from \eqref{eq:limit-barriers} and the monotonicity of $F$ that
\[
\frac{F(x-T)-F(T)}{x}\leq\frac{U(x,t)}{x}\leq\frac{F(x+T)}{x}, \qquad x>0,\quad |t|\leq T.
\]
By \eqref{eq:F-asymptotic}, both outer terms converge to $1$ as $x\to+\infty$. Hence
\[
\lim_{x\to+\infty}\sup_{|t|\leq T}
\left|\frac{U(x,t)}{x}-1\right|=0.
\]
Since $T>0$ is arbitrary, this proves \eqref{eq:space-asymptotic} and completes the proof 
of Theorem \ref{T1.1}.
\end{proof}

\section*{Disclosure statement}
The authors declare that they have no competing interests.

\section*{Author contributions}
Both authors contributed equally to the conception of
the study, the development of the mathematical proofs,
and the preparation of the manuscript.
Both authors read and approved the final manuscript.

\section*{Funding}
The authors received no specific funding for this work.

\section*{Data availability statement}
Data sharing is not applicable to this article as no
new data were created or analyzed in this study.

\end{document}